\documentclass[a4paper, 12pt, reqno]{amsart}

\usepackage[english]{babel}
\usepackage[all]{xy}

\usepackage{amsfonts, amsmath, amssymb, amsthm}
\usepackage[shortlabels]{enumitem}
\setlist[enumerate]{label=\normalfont{(\arabic*)}}
\usepackage[colorlinks=true, linkcolor=blue, citecolor=blue]{hyperref}
\usepackage{tikz-cd}
\usepackage{subdepth} % Спасти двойные нижние индексы

\usepackage{xifthen}

\advance\hoffset-20mm
\advance\textwidth40mm

\newcommand{\bb}{\mathbb}

\newcommand{\Ga}{\bb{G}_\mathrm{a}}

\newcommand{\reg}{\mathrm{reg}}

\DeclareMathOperator{\Ker}{Ker}

\newcommand{\gcq}[2]{#1 / \! / #2}
\newcommand{\insertText}[2][]{%
    \ifthenelse{\isempty{#1}}{%
        \quad \text{#2} \quad%
    }{%
        #1 \text{#2} #1%
    }%
}

\newcommand{\KK}{
    \mathbb{K}
}
\newcommand{\TT}{
    \mathbb{T}
}
\newcommand{\HH}{
    \mathbb{H}
}
\newcommand{\ZZ}{
    \mathbb{Z}
}
\newcommand{\T}{
    \mathrm{T}
}

\renewcommand{\d}{
    \mathrm{d}
}

\renewcommand{\div}{
    \mathrm{div}
}

\newcommand{\Aut}{
    \mathrm{Aut}
}
\newcommand{\SAut}{
    \mathrm{SAut}
}
\newcommand{\restrict}[2]{
    \left.
    \kern-\nulldelimiterspace{#1}
    \right|_{#2}
}

\newtheorem{counter}{}[section]

\theoremstyle{definition}

\newtheorem{ex}[counter]{Example}
\newtheorem{de}[counter]{Definition}
\newtheorem{const}[counter]{Construction}

\theoremstyle{plain}

\newtheorem{lemm}[counter]{Lemma}
\newtheorem{prop}[counter]{Proposition}
\newtheorem{theor}[counter]{Theorem}

\theoremstyle{remark}
\newtheorem{rema}[counter]{Remark}

\begin{document}

%%%%%%%%%%%%%%%%%%%%%%%%%%%%%%

\date{}
\title[Flexibility of total coordinate spaces]{Flexibility of total coordinate spaces}

\author[]{Dmitriy Chunaev}
\address{HSE University, Faculty of Computer Science, Pokrovsky Boulvard 11, Moscow, 109028 Russia,
\linebreak
Lomonosov Moscow State University, Leninskie gory, 1, Moscow, 119991, Russia}
\email{dchunaev@hse.ru}

\author[]{Sergei Gaifullin}
\address{HSE University, Faculty of Computer Science, Pokrovsky Boulvard 11, Moscow, 109028 Russia,
\linebreak
Lomonosov Moscow State University, Leninskie gory, 1, Moscow, 119991, Russia}
\email{sgayf@yandex.ru}

\author[]{Kirill Shakhmatov}
\address{HSE University, Faculty of Computer Science, Pokrovsky Boulvard 11, Moscow, 109028 Russia}
\email{kshahmatov@hse.ru}

\thanks{The research was supported by the Russian Science Foundation, grant No. 25-21-00277. }


%%%%%%%%%%%%%%%%%%%%%%%%%%%%%%

\begin{abstract}
We prove that if an affine variety is flexible in codimension one, then the total coordinate space is flexible in codimension one. Also we show that generic flexibility of a variety does not imply generic flexibility of the total coordinate space.
\end{abstract}

\maketitle

%%%%%%%%%%%%%%%%%%%%%%%%%%%%%%

\section{Introduction}

Let $\KK$ be an algebraically closed field of characteristic zero.  Consider a normal affine algebraic variety $X$ over $\KK$. Following \cite{AFKKZ}, by {\it group of special automorphisms} of $X$ we mean the subgroup of the automorphism group $\Aut(X)$ generated by all $\Ga$-subgroups, that is, algebraic subgroups isomorphic to the additive group $(\KK,+)$. An affine algebraic variety is called \textit{flexible} if every regular point is flexible, that is, its tangent space is spanned by tangent vectors to $\Ga$-orbits. According to~\cite[Theorem~0.1]{AFKKZ}, for an affine variety $X$ of dimension $\geq 2$, the flexibility of $X$ is equivalent to the transitivity of the $\SAut(X)$-action on the regular locus $X^{\mathrm{reg}}$ and is equivalent to the infinite transitivity of the $\SAut(X)$-action on~$X^{\mathrm{reg}}$. It is noted, for example, in~\cite{GSh2} that the same technique provides infinite transitivity of the $\SAut(X)$-action on any $\SAut(X)$-orbit of dimension at least 2. So, the phenomenon of infinite transitivity takes place not only for flexible varieties but also, for example, for varieties of dimension~$\geq 2$ with an open $\SAut(X)$-orbit. Such varieties are called {\it generically flexible}. One more natural class of varieties is {\it flexible in codimension one varieties}, i.e. varieties $X$ with an open $\SAut(X)$-orbit $\mathcal{O}$ such that the complement $X\setminus \mathcal{O}$ has codimension at least 2 in $X$. It is easy to see that for normal varieties flexibility implies flexibility in codimension one, and  flexibility in codimension one implies generic flexibility. Both inclusions of these classes of varieties are strict. Indeed, in~\cite{K} Kovalenko considers examples of Gizatullin surfaces that are flexible in codimension one but not flexible. In~\cite{G} the second author constructs an example of a generically flexible variety that is not flexible in codimension one, see also~\cite{N}. 

One of the possible approaches to the study of automorphisms of a variety is to consider the Cox realization of a given variety. Let us remind that the Cox realization is a canonical way to obtain a normal variety $X$ satisfying some technical conditions as a quotient of an open subspace in an affine variety $\overline{X}$ by an action of a diagonalizable group. The variety $\overline{X}$ is called {\it total coordinate space} of the variety $X$. In the case of an affine variety $X$ we need not come to a proper open subset, so $X\cong \overline{X}/\!/N$. Here $N$ is the Neron-Severi quasitorus. The total coordinate space  often has better properties than the initial variety. For example, if the divisor class group $\mathrm{Cl}(X)$ is free and finitely generated, the variety $\overline{X}$ is factorial, see for example~\cite{Ar}. It is proved in~\cite{AG10} that each automorphism of $X$ can be lifted to an automorphism of $\overline{X}$ normalizing $N$. So, automorphisms of a variety and its total coordinate space are in close connection.

It is a natural question whether flexibility/generic flexibility/flexibility in codimension one of a variety implies flexibility/generic flexibility/flexibility in codimension one of its total coordinate space and vice versa. An attempt to investigate the connection between flexibility of $X$ and its total coordinate space was made in~\cite{APS}. The authors proved that if $X$ is A-covered, i.e. is covered by open subsets isomorphic to affine spaces, and flexible, then $\SAut(X)$ acts infinitely transitively on the universal torsor $\widehat{X}$. Here $\widehat{X}$ is the preimage of the regular locus $X^{\mathrm{reg}}$ with respect to the quotient morphism $q\colon \overline{X}\rightarrow X$. In the present paper we investigate these questions. The key technical tool  is Proposition~\ref{pcr}, which gives a criterion for the flexibility of a point $y\in \widehat{X}$ in terms of tangent space. Using this, we prove that the generic flexibility of $X$ does not imply the generic flexibility of $\overline{X}$. At the same time, flexibility in codimension one of $X$ implies flexibility in codimension one of $\overline{X}$. This gives us a way to develop many examples of varieties that are generically flexible but not flexible in codimension one. Moreover, we construct an example of iterated Cox realization such that generic flexibility disappears first, and then reappears, see Example~\ref{prim} and Remark~\ref{cep}. More precisely, in this example $X$ is generically flexible but not flexible in codimension one, $\overline{X}$ is not generically flexible, and $\overline{\overline{X}}$ is flexible. The question whether flexibility of $X$ implies flexibility of $\overline{X}$ remains open. Indeed, by our technique, we can prove that $\widehat{X}$ is flexible. But $\overline{X}^{reg}$ can be bigger than $\widehat{X}$. That is, it is possible to have smooth preimages of a singular point in $X$. It seems that this point can be non-flexible, but we do not have any examples of this situation. The problem is that the only known examples of flexible in codimension one but not flexible varieties are Gizatullin surfaces from Kovalenko's example. So, production of examples of flexible in codimension one but not flexible varieties is an actual problem in this field. In a forthcoming paper by the second author joint with Perepechko and Pal a natural candidate for such varieties is considered.

\subsection*{AI statement}

No artificial intelligence (AI) tools were used in the preparation of this manuscript.

%%%%%%%%%%%%%%%%%%%%%%%%%%%%%%

\section{Preliminaries}

\subsection{Locally nilpotent derivations}
\label{os}
In this section we gather preliminaries on the field of locally nilpotent derivations. Detailed information in this area can be found, for example, in the book~\cite{Fr}. 

Let $A$ be an integral domain over the field $\mathbb{K}$. We assume that the algebra~$A$ is finitely generated, i.e. it is the algebra $\mathbb{K}[X]$ of regular functions on an affine variety~$X$.

\begin{de}
   By  a {\it derivation} of the algebra $A$ we mean a linear operator $\delta\colon A\rightarrow A$ satisfying the Leibniz rule:
    $\delta(ab)=a\delta(b)+b\delta(a)$.
\end{de}
\begin{de}
A derivation $\delta\colon A\rightarrow A$ is called {\it locally nilpotent} (LND), if for each $a\in A$ there exists a positive integer~$n$ such that $\delta^n(a)=0$.
\end{de}

Suppose we have a grading on $A$ by a commutative group~$G$
$$
A=\bigoplus_{g\in G}A_g.
$$
A derivation $\delta$ is called homogeneous if it takes homogeneous elements to homogeneous ones. It is easy to show that for each homogeneous LND $\delta$ there exists $g_0\in G$ such that $\delta$ maps $A_g$ to $A_{g+g_0}$. The element $g_0$ is called the {\it degree} of the derivation $\delta$. It is not difficult to prove that every derivation can be decomposed into a finite sum of homogeneous ones, which are called {\it homogeneous components} of the derivation. 

Suppose we have a $\mathbb{Z}$-grading. Let $\delta$ be an LND of $A$. Then $\delta=\sum\limits_{i=l}^k\delta_i$. In~\cite{R} it is proved that the extremal components $\delta_l$ and $\delta_k$ are also locally nilpotent. This implies that a $\mathbb{Z}$-graded algebra admits a nonzero LND if and only if it admits a nonzero $\mathbb{Z}$-homogeneous LND. This statement can be easily extended to the case of a $\mathbb{Z}^n$-grading.

Locally nilpotent derivations are closely related to automorphisms of the algebra (the variety). Namely, we can consider the {\it exponent } of an LND $\delta$
$$
\exp(\delta)=\mathrm{id}+\delta+\frac{\delta^2}{2!}+\frac{\delta^3}{3!}+\ldots
$$
Since $\delta$ is locally nilpotent, when we apply $\exp(\delta)$ to an element $a\in A$, the sum is finite. The exponent of an LND is an automorphism. Moreover, each LND $\delta$ corresponds to the following subgroup of automorphisms 
$$
\mathcal{H}_\delta=\{\exp(s\delta)\mid s\in\KK\}.
$$
This is a $\mathbb{G}_a$-subgroup, i.e., an algebraic subgroup of the automorphism group (the automorphism group itself usually is not algebraic) isomorphic to the additive group of the field~$\KK$.

Gradings on $A=\KK[X]$ by the free abelian group $\mathbb{Z}^n$ are in a natural bijection with algebraic actions of the algebraic torus $T=(\mathbb{K}^\times)^n$ on $X$. (Here $\mathbb{Z}^n$ is identified with the group of characters $\mathfrak{X}(T)$ of the torus $T$.) An LND $\delta$ is $\mathbb{Z}^n$-homogeneous if and only if the torus $T$ is contained in the normalizer of the corresponding $\mathbb{G}_a$-subgroup $\mathcal{H}_\delta$. We often say that  a derivation is $T$-homogeneous instead of  $\mathfrak{X}(T)$-homogeneous.

\begin{de}
A variety $X$ is called {\it rigid}, if the algebra $\KK[X]$ does not admit any nonzero LNDs.
\end{de}

\subsection{Cox ring}

We recall some facts about Cox rings. Detailed survey in this field can be found in~\cite{ADHL}.

Let $X$ be an irreducible normal algebraic variety with a finitely generated divisor class group $\mathrm{Cl}(X)$ and with only constant invertible functions. We want to introduce the definition of {\it Cox ring} of the variety $X$. Denote by $\mathrm{WDiv}(X)$ the group of Weil divisors of the variety $X$ and fix a subgroup $K \subseteq \mathrm{WDiv}(X)$ which projects surjectively onto $\mathrm{Cl}(X)$. Introduce the following linear spaces:
\begin{equation*}
    \mathcal{O}(X, D) = \{f \in \KK(X) \,\, | \,\, \mathrm{div}(f) + D \geqslant 0 \} \cup \{ 0 \}.
\end{equation*}

Consider the ring $T_K(X) := \bigoplus_{D \in K} \mathcal{O}(X, D)$. Multiplication on homogeneous components of this ring coincides with multiplication in the field $\KK(X)$ and extends by distributivity to arbitrary elements. Let $K_0 \subset K$ be the kernel of the projection $K \xrightarrow{} \mathrm{Cl}(X)$. Fix compatible bases of the free abelian groups $D_1, \ldots, D_s$ of $K$ and $D_1^0 = d_1D_1, \ldots, D_r^0 = d_rD_r$ of $K_0$, where $r \leqslant s$.

We call a set of rational functions $\mathfrak{F} = \{ F_D \in \KK(X) \,\, | \,\, D \in K_0 \}$ {\it coherent} if $\mathrm{div}(F_D) = D$ and $F_{D+D'} = F_D  F_{D'}$. Obviously, the family $\mathfrak{F}$ is determined by the functions $F_{D_i^0}$, $i = 1, \ldots, r$, since for $D = a_1D_1^0 + \ldots + a_rD_r^0$ we have $F_D = F_{D_1^0}^{a_1} \ldots F_{D_r^0}^{a_r}$.

Fix some coherent family $\mathfrak{F}$. Let the divisors $D, D' \in K$ and $D - D' \in K_0$. The map $f \mapsto F_{D - D'}f$ defines an isomorphism between vector spaces $\mathcal{O}(X, D)$ and $\mathcal{O}(X, D')$. It is easy to check that the linear span of elements of the form $f - F_{D - D'}f$ over all $D, D'$ with $D - D' \in K_0$ and all $f \in \mathcal{O}(X, D)$ is an ideal of $T_K(X)$, which we denote by $I(K, \mathfrak{F})$. Define the {\it Cox ring} of the variety $X$ as follows:
\begin{equation*}
    R_{K, \mathfrak{F}}(X) = T_K(X)/I(K, \mathfrak{F}).
\end{equation*}

Since $K/K_0 \simeq \mathrm{Cl}(X)$, the ring $R_{K, \mathfrak{F}}(X)$ carries a natural $\mathrm{Cl}(X)$-grading. This ring, up to isomorphism of graded rings, is independent of the choice of $K$ and $\mathfrak{F}$, see, for example, \cite[Proposition 3.2]{Ar}. Therefore, in what follows we will denote it by $\mathcal{R}(X)$.

By AMDS, we mean an {\it affine Mori-dream space}, i.e., an affine variety admitting a finitely generated Cox ring. Now assume the variety $X$ is AMDS. Then we can consider the spectrum of the ring $\mathcal{R}(X)$, which we will call {\it total coordinate space} and denote it by $\overline{X}$.
Define the {\it Neron-Severi quasitorus} as the quasitorus, i.e. a diagonalizable group, whose character group is isomorphic to $\mathrm{Cl}(X)$, and denote it by $N(X)$ or $N$. Since the ring $\mathcal{R}(X)$ is $\mathrm{Cl}(X)$-graded, the affine variety $\overline{X}$ carries an action of the quasitorus $N$. Denote the algebra of invariants under this action by $\mathcal{R}(X)^{N}$.
Since $X \simeq \mathrm{Spec}(\mathcal{R}(X)^{N})$, the variety $X$ is the algebraic quotient of the variety $\overline{X}$ by the action of $N$. The quotient morphism $q \colon \overline{X} \xrightarrow{} X \simeq \overline{X}/\!/N$ is called {\it Cox realization} for the variety $X$. We will use these notations throughout.

Let us recall that a graded ring is called {\it factorially graded} if each homogeneous element has unique decomposition to a product of homogeneously irreducible ones, i.e. homogeneous elements that can not be decomposed onto a product of two non-invertible homogeneous elements. An action of a quasitorus on a variety $X$ corresponds to a grading on $\KK[X]$. We say that $X$ is factorially graded if $\KK[X]$ is. The following proposition gives a criterion that the quotient morphism of an affine variety by the action of a quasitorus is the Cox realization for the quotient.

\begin{prop}\cite[Proposition~2.3]{AG10}\label{pag}
    Let $q\colon \overline{X} \rightarrow  X$ be the Cox realization of an affine variety $X$. Suppose $Q$ is a quasitorus acting on an irreducible affine variety $Z$, which is factorially graded with regard to this action. Let $\pi\colon Z \rightarrow Z//Q$ be the quotient morphism. Suppose that there exists an isomorphism $\phi\colon Z//Q \rightarrow X$. Then the following conditions are equivalent.

    (i) There exists an open $Q$-invariant subset $U \subseteq Z$ such that $\mathrm{codim}_Z(Z \setminus U) \geq 2$, the $Q$-action on $U$ is free and each fiber of $\pi$ having nonempty intersection with $U$ is a $Q$-orbit.

    (ii) There exist an isomorphism $\mu\colon Q \rightarrow N$ and an isomorphism $\xi \colon Z \rightarrow \overline{X}$ such that $\xi(gz) = \mu(g)\xi(z)$ for all $g \in Q$, $z \in Z$, and the following diagram is commutative:

    $$
\xymatrix{ & Z \ar[d]^{\pi} \ar[rr]^{\xi} & & \overline{X}
\ar[d]_{q} &
\\
& Z/\!/Q \ar[rr]^{\phi} & & X. & }
$$

\end{prop}

Denote by $\widehat{X} := q^{-1} (X^{reg})$ the preimage of the regular locus. By~\cite[Proposition 2.2]{H}, the variety $\widehat{X}$ is a big open subset in $X$, i.e., $\mathrm{codim}(X \setminus \widehat{X}) \geqslant 2$.

\subsection{Trinomial varieties}

Let us give a definition of a trinomial variety according to~\cite{H-W}.

\begin{const}\label{odyn} \cite[Construction 1.1]{H-W}. Suppose we are given positive integers~$r$ and~$n$, a nonnegative integer  $m$ and $q \in \left\{ {0, 1} \right\}$. Let us fix a partition  $n = n_{q} +  \ldots+ n_{r}$ of~$n$ into positive integer summands. 
Consider the polynomial algebra $B$ in $m+n$ variables. We denote these variables by $T_{ij}$ and~$S_k$:
$$
B= \KK \left[ {T_{ij}, S_{k} \,|\, q \leq i \leq r, \!\ 1 \leq j \leq n_{i}, \!\ 1 \leq k \leq m} \right].
$$
For each $i = q, \ldots, r$ we fix a tuple of positive integers $l_{i} = \left( {l_{i1},  \ldots , l_{in_{i}}} \right)$. So we can consider the following monomial:
$$
	T_{i}^{l_{i}} = T_{i1}^{l_{i1}}  \ldots T_{in_{i}}^{l_{in_{i}}} \in B. 
$$
Now we define the {\it trinomial algebra} $R(A)$, which we construct by some data $A$.  These data are different for two types of trinomial algebras. 
\par \emph{Type I.} $ q = 1, \!\ A = (a_{1},  \ldots, a_{r}), \!\ a_{j} \in \KK, \!\ a_{i} \neq a_{j} $ if $i \neq j$.  Let us put  $I = \left\{ {1, \ldots, r - 1} \right\}$ and 
\begin{equation*}
	g_{i} = T_{i}^{l_{i}} - T_{i+1}^{l_{i+1}} - (a_{i+1} - a_{i}) \in B, \ i \in I.
\end{equation*}
\par \emph{Type II.} $ q = 0$, 
\begin{equation*}
	A = \begin{pmatrix}
		a_{10} \ a_{11} \ a_{12} \cdots a_{1r} \\
		a_{20} \ a_{21} \ a_{22} \cdots a_{2r} \\
	\end{pmatrix}
\end{equation*}
is a matrix with elements from $\mathbb{K}$ such that every two columns are linearly independent. Let us put $I = \left\{ {0,  \ldots , r - 2} \right\}$ and 
\begin{equation*}
	g_{i} = \det \begin{pmatrix}
		T_{i}^{l_{i}} \ T_{i+1}^{l_{i+1}} \ T_{i+2}^{l_{i+2}} \\
		a_{1i} \ a_{1i+1} \ a_{1i+2}\\
		a_{2i} \ a_{2i+1} \ a_{2i+2}
	\end{pmatrix} \in B, \ i \in I.
\end{equation*}
For both types $R(A) = B/(g_{i}\, |\, i \in I)$.
\end{const}
\begin{de} The variety $X(A) = \mathrm{Spec}(R(A))$ is called a {\it trinomial variety}.  The type of a trinomial variety is the type of the corresponding trinomial algebra.\end{de} 

\begin{rema}
It is easy to see that the dimension of $X(A)$ equals $m+n-r+1$.
\end{rema}

\begin{rema} By definition, each trinomial variety $X(A)$ is isomorphic to a product of another trinomial variety $Y(A)$ and an $m$-dimensional affine space $X(A)\cong Y(A)\times \mathbb{A}^m$. To obtain the algebra of regular functions on  $Y(A)$ one should eliminate generators $S_k$  from $R(A)$. The type of $Y(A)$ coincides with the type of $X(A)$.
\end{rema}

Let $X$ be a trinomial hypersurface of Type II, i.e. $$X=\{T_0^{l_0}+T_1^{l_1}+T_2^{l_2}=0\}\subseteq \KK^n.$$ 

For each $i=0,1,2$, let $d_i:=\text{gcd}(l_{i1},\ldots,l_{in_i})$.
Further we assume that $n_il_{i1}>1$ for $i=0,1,2$ or, equivalently, the defining polynomial does not contain a linear term; otherwise the hypersurface $X$ is isomorphic to the affine space $\KK^{n-1}$. Under this assumption, the trinomial hypersurface $X$ is factorial if and only if $d_0,d_1,d_2$ are pairwise coprime \cite[Theorem~1.1~(ii)]{HH}.

%%%%%%%%%%%%%%%%%%%%%%%%%%%%%%

\section{Descent of actions for Cox realizations}

Suppose a quasitorus $H$ acts on an irreducible affine variety $Y$. Fix a point $y\in Y$. Let $W(Y,H,y)$ be the subspace in the tangent space $\T_yY$ generated by tangent vectors of orbits $\mathcal{U}y$, for all $\Ga$-subgroups $\mathcal{U}\subseteq \Aut(Y)$, commuting with $H$.

\begin{lemm}\label{l1}
    Let $\pi\colon Y\rightarrow X=\gcq{Y}{H}$ be the categorical quotient. Assume that for every point $y$ in a dense open subset $U\subseteq Y$ the tangent space $\T_y Y$ is generated by the subspaces $\T_y (H y)$ and $W(Y,H,y)$. Then the variety $X$ is generically flexible. 
\end{lemm}
\begin{proof}
Denote $x=\pi(y)$.
Consider the differential $d_y \pi\colon \T_yY\rightarrow \T_xX$. Since $H y\subseteq \pi^{-1}(x)$, we have
    $$T_y (H y)\subseteq \Ker d_y \pi.$$ 

    Since $\pi$ is surjective, there exists a dense open subset $V\subseteq Y$ such that for each $y\in V$ the differential $d_y \pi$ is surjective. So, for $y\in V\cap U$ we have 
    $$\T_xX= \mathrm{Im}\,d_y\pi=d_y\pi(W(Y,H,y)).$$
    The mapping $d_y\pi$ takes tangent vectors of $\Ga$-actions on $Y$, commuting with $H$, to tangent vectors of induced $\Ga$-actions on~$X$.
    Hence, the space $d_y\pi(W(Y,H,y))$ is generated by the tangent vectors to the descended $\Ga$-subgroups. Therefore, each point $x=\pi(y)$ for $y\in U\cap V$ is flexible. So, $X$ is generically flexible.

\end{proof}

\begin{ex}
    Let us take $Y$ be $\mathrm{GL}_n(\KK)$ and $H$ be the central torus $\{\lambda E\mid\lambda\in \KK\}$. The group $\mathrm{GL}_n(\KK)$ is generated by $H$ and root $\Ga$-subgroups, which commute with $H$. 
    Then by Lemma~\ref{l1}, $\gcq{Y}{H}=\mathrm{PGL}_n(\KK)$ is generically flexible. Actually $X=\mathrm{PGL}_n(\KK)$ is even flexible since all points are in one $\Aut(X)$-orbit. 
\end{ex}

In case of Cox realization, one can guarantee the surjectivity of the differential in any preimage of a regular point. Moreover, the action of the Neron-Severi quasitorus on the preimage $\widehat{X}$ of the regular locus $X^{\mathrm{reg}}$ is free. This allows to prove the following proposition.

\begin{prop}\label{pcr}
Let $q \colon Y \to X = \gcq{Y}{N}$ be a Cox realization of an irreducible affine variety~$X$. Let $y \in q^{-1}(X^\reg)$ be a point. The following conditions are equivalent.
\begin{enumerate}
    \item The tangent space $T_y Y$ is generated by the subspace $T_y (N  y)$ and $W(Y,N,y)$;
    \item The point $q(y) \in X$ is flexible.
\end{enumerate}
\end{prop}

\begin{proof}
There exists an open neighborhood $U \subseteq X$ of the point $x = q(y)$ such that $$q^{-1}(U) \cong U \times N$$ 
and the morphism $q$ is the natural projection $U \times N \to U$, see the proof of~\cite[Proposition~2.2]{AG10} or~\cite[Remark~1.3.2.7]{ADHL}. In particular, the differential $d_y q \colon T_y Y \to T_x X$ is a surjective linear map. Since 
$$T_y (N y) = T_y (q^{-1}(x)) \subseteq \Ker d_y q$$ 
and
$$
\dim Y - \dim X = \dim T_y Y - \dim T_x X =
\dim N = \dim T_y (N y),
$$
we have $T_y (N  y) = \Ker d_y q$. The assertion now follows from the fact that $d_y q$ maps tangent vectors of $\Ga$-actions on $Y$, commuting with $N$, to tangent vectors of induced $\Ga$-actions on~$X$.
\end{proof}

\begin{rema}
    The subspaces $T_y (N y)$ and $W(Y,N,y)$ of $T_yY$ can intersect nontrivially; see Example~\ref{e2}. So, the condition $$T_yY=T_y (N y)+W(Y,N,y)$$ does not imply 
    $T_yY=T_y (N y)\oplus W(Y,N,y)$. 
\end{rema}
\begin{ex}\label{e2}
    Consider the hypersurface $X=\{xy-zw=0\}$ in $\mathbb{A}^4$. It is toric. By~\cite{C}, the Cox ring $\mathcal{R}(X)$ is isomorphic to the polynomial algebra in 4 variables. 
    $\mathcal{R}(X)=\KK[a,b,c,d]$. Here $N\cong \KK^\times$ and the corresponding $\mathbb{Z}$-grading on $\KK[a,b,c,d]$ defined by $\deg a=\deg b=1$, $\deg c=\deg d =-1$. We have the following LNDs of degree zero:
    $$
    a\frac{\partial}{\partial b}, \qquad b\frac{\partial}{\partial a}, \qquad c\frac{\partial}{\partial d},\qquad d\frac{\partial}{\partial c}. 
    $$
    It is easy to see that in the point $y=(1,1,1,1)$ the corresponding vector fields generate the whole tangent space. Denote $Y : = \mathrm{Spec} (\mathcal{R}(X))$. So we have
    $$
    T_yY=W(Y,N,y)\supseteq T_y(N y)=T_yq^{-1}(q(y)). 
    $$
\end{ex}

\begin{ex}
    Let us consider the variety $X_2$ which is a particular case of generically flexible but not flexible in codimension one varieties constructed in~\cite{G}. Remind that 
    $$X_2=(Z\times \mathbb{A}^2)/\KK^\times,$$ 
    where $Z=\{xy^4+z^4+w^4=0\}\subseteq \mathbb{A}^4$, coordinates on $\mathbb{A}^2$ are $u$ and $v$, and $\KK^\times$ acts by $$t\cdot (x,y,z,w,u,v)=(x,ty,tz,tw,t^{-1}u, t^{-1}v).$$ 
    Proposition~\ref{pag} implies that the quotient realization $q\colon Z\times \mathbb{A}^2\rightarrow X_2$ is the Cox realization of $X_2$. Indeed, one can take $U=(Z\times \mathbb{A}^2)\setminus \left(\{y=z=w=0\}\cup \{u=v=0\}\right)$. It is easy to see that all the conditions of Proposition~\ref{pag} hold. For any point $p\in (Z\times \mathbb{A}^2)\setminus U$ we have $q^{-1}(q(p))\neq \KK^\times\cdot p$. Therefore, $U=q^{-1}(X^{\mathrm{reg}})$.
    
    Now we have $4$ LNDs commuting with $\KK^\times$:
    $$
    \delta_{1}(x,y,z,w,u,v)=(4z^3u^3,0,-y^4u^3, 0,0,0), \qquad \delta_{2}(x,y,z,w,u,v)=(4w^3u^3,0,0,-y^4u^3,0,0),
    $$
    
    $$
    \delta_3=u\frac{\partial}{\partial v}, \qquad \delta_4=v\frac{\partial}{\partial u}.
    $$
    Consider 5 vectors in $T_p(Z\times \mathbb{A}^2)$: four given by the vector fields corresponding to LNDs $\delta_1, \delta_2, \delta_3$, and $\delta_4$, and the tangent vector to $\KK^\times$-orbit. 
    It is easy to see that at any point $p$ such that $y(p)\neq 0$, $u(p)\neq 0$, and $v(p)\neq 0$ these 5 vectors are linearly independent. Since $\dim (Z\times\mathbb{A}^2)=5$, these 5 vectors generate $\T_p(Z\times \mathbb{A}^2)$. So, 
    $$\T_p(Z\times \mathbb{A}^2)=\T_p(\KK^\times  p)+W(Z\times \mathbb{A}^2,\KK^\times, p).$$
    
    If we have a point $r\in U\cap \{y\neq 0\}$, we can move it to a point $p\in U$ such that $y(p)=y(r)\neq 0$, $u(p)\neq 0$ and $v(p)\neq 0$ by translations $u\to u+\lambda v$ and $v\to v+\lambda u$. Since these translations are automorphisms of $Z\times\mathbb{A}^2$ commuting with $\KK^\times$-action, we have 
    $$\T_r(Z\times \mathbb{A}^2)=\T_r(\KK^\times  r)+W(Z\times \mathbb{A}^2,\KK^\times, r).$$
    Thus, by Proposition~\ref{pcr}, the set 
    $q(U\cap\{y\neq 0\})=X_2\setminus q( \{y=0\})$ consists of flexible points; compare~\cite[Lemma~4.5]{G}.

    Now, let us prove that all points $q(s)\in q(\{y=0\})$ are not flexible. Indeed, let us check that $W(Z\times\mathbb{A}^2,\KK^\times, s)+\T_s(\KK^\times  s)\subseteq \{\d y=0\}$. It is obvious that the second coordinate of the tangent vector to $\KK^\times  s$ is zero. So, we need only to prove that $\delta(y)=0$ for each LND $\delta$ commuting with $\KK^\times$-action. For such an LND $\delta$ we have $\delta(x)=f(x,yu,yv,zu,zv,wu,wv)$. Consider the following $\ZZ$-grading on $\KK[Z\times \mathbb{A}^2]$: 
    $$\deg x=-4, \deg y=1, \deg z=\deg w=\deg u=\deg v=0. $$
    If $\delta$ is $\ZZ$-homogeneous of degree $\leq 0$, we obtain 
    $\deg \delta(x)<0$. Hence, $x\mid \delta(x)$, and therefore, $\delta(x)=0$. Consider the field $\mathbb{L}=\KK(x)$. The LND $\delta$ induces an LND of $\{y^4+z^4+w^4=0\}\times \mathbb{A}^2$ commuting with $\KK^\times$-action $t\cdot(y,z,w,u,v)=(ty,tz,tw,t^{-1}u, t^{-1}v)$. By ABC-theorem, see~\cite[Theorem~2.48]{Fr}, $\delta(y)=\delta(z)=\delta(w)=0$.  
\end{ex}

% Fixed Points with Rigid Fibers
%\begin{lemm} \label{FPRF.le}
%Let $f \colon Z \to W$ be an equivariant morphism of $\Ga$-%varieties. Consider a point $z \in Z$ and denote $w = f(z)$. Assume %that the fiber $f^{-1}(w)$ is rigid. Then the point $z$ is fixed in %$Z$ if and only if the point $w$ is fixed in $W$.
%\end{lemm}

%\begin{proof}
%If $z$ is fixed, then $w$ is fixed since $f$ is equivariant. Assume %that $w$ is fixed. Then for each $z' \in f^{-1}(w)$ and $a \in \Ga$ %we have
%$$
%f(a \cdot z') = a \cdot f(z') = a \cdot w = w,
%$$
%hence the fiber $f^{-1}(w)$ is invariant. Since this fiber is %rigid, every point $z' \in f^{-1}(w)$ is fixed.
%\end{proof}

%\begin{coro}
%Let $y \in q^{-1}(X^\reg)$ be a point and $v \in T_y Y$ be a %nonzero tangent vector of a $\Ga$-action on $Y$, commuting with %$Q$. Then $d_y q(v) \ne 0$.
%\end{coro}

%\begin{proof}
%The fibers of the map $q \colon q^{-1}(X^\reg) \to X^\reg$ are %isomorphic to $Q$. Since the variety $Q$ is rigid, the assertion %follows from Lemma~\ref{FPRF.le}.
%\end{proof}

%%%%%%%%%%%%%%%%%%%%%%%%%%%%%%

\section{Lifting of flexibility in codimension one}

The following proposition is just a slightly modified~\cite[Proposition~4]{GSh}. However, in that paper, it was proved for an AMDS $Y$. Nevertheless, using the result of~\cite[Proposition 6]{Sh}, we can generalize this proposition to an arbitrary affine variety $Y$.

\begin{prop}\label{pp2}
Assume $T$ is a torus acting on $Y$. Let $G$ be the subgroup in $\Aut(Y)$ generated by $T$ and $\SAut(Y)$. Suppose $Y$ is not flexible in codimension one. Then there is a $G$-invariant prime divisor $D\subseteq Y$.
\end{prop}
\begin{proof}
     Suppose that there is no $G$-invariant prime divisor $D\subseteq Y$. Then there does not exist a nonconstant rational $G$-invariant $f$, otherwise every component of $\div(f)$ would be a $G$-invariant prime divisor due to the connectedness of $G$. 
     
     Since the group $G$ is generated by algebraic groups (i.e., is algebraically generated), an analogue of Rosenlicht's theorem holds for it, see~\cite[Theorem 1.13]{AFKKZ}. Then there is an open $G$-orbit $X \subseteq Y$, moreover, $\mathrm{codim} (Y \setminus X) \geqslant 2$. Since $G$ is algebraically generated, $X$ is an algebraic variety, see~\cite[Proposition~1.3]{AFKKZ}.

     By~\cite[Proposition 6]{Sh} $\SAut(Y)$ acts transitively on $X$ , so $Y$ is flexible in codimension one.

\end{proof}

\begin{theor}\label{mt1}
Let $X$ be an AMDS. Suppose $X$ is flexible in codimension one.  Then its total coordinate space $\overline{X}$ is flexible in codimension one.
\end{theor}
\begin{proof}
    Suppose $\overline{X}$ is not flexible in codimension one. We take $T=N^0$ and consider $G$, the subgroup of $\mathrm{Aut}(\overline{X})$ generated by $T$ and $\mathrm{SAut}(\overline{X})$. By Proposition~\ref{pp2}, there exists a $G$-invariant prime divisor $D\subseteq \overline{X}$. 
    Since $D$ is $T$-invariant, the projection $q(D)$ is a divisor.  
    
    Note that $\widehat{X}=q^{-1}(X^{\mathrm{reg}})$ is a big open subset, therefore, $\widehat{X}\cap D\neq \varnothing$. Let us take a point $y\in \widehat{X}\cap D$. We have $\T_y (G y)\subseteq \T_y D\subsetneq T_y\overline{X}$. This proves that the point $x=q(y)$ is not flexible. Since this is true for every $x\in X^{\mathrm{reg}}\cap q(D)$, we obtain a contradiction with the fact that $X$ is flexible in codimension one. 
\end{proof}

%%%%%%%%%%%%%%%%%%%%%%%

\section{Example of non-lifting of generic flexibility to the total coordinate space}

The following example shows that generic flexibility does not lift to the total coordinate space.

\begin{ex}\label{prim}

Consider the trinomial hypersurface $Y$ given by the equation
\begin{equation*}
    xy^3 + z^4u^4 + v^4w_1^4w_2^4w_3^4 = 0.
\end{equation*}

Define on it an action of the one-dimensional torus $\TT$ by specifying the degrees of the generators of the coordinate algebra:
\begin{equation*}
    \deg(x) = 0,\quad \deg(y) = 4,\quad \deg(z) = 4,\quad \deg(u) = -1,\quad \deg(v) = 4,
\end{equation*}
\begin{equation*}
    \deg(w_1) = -1,\quad \deg(w_2) = 0,\quad \deg(w_3) = 0.
\end{equation*}

The degrees of all monomials in the equation are equal to $12$, so the torus action is well defined. Denote by $i$ a square root of $-1$ and define an action of the cyclic  group $\mathcal{C}_4 := \langle \alpha \rangle_4$ on the algebra $\KK[Y]$:
\begin{equation*}
    \alpha\cdot w_1 = i w_1,\qquad \alpha\cdot w_2 = i w_2,\qquad \alpha\cdot w_3 = i w_3,
\end{equation*}
while the remaining coordinate functions are $\mathcal{C}_4$-invariant. We have obtained an action of the quasitorus $\HH := \TT \times \mathcal{C}_4$ on $Y$.

We prove that the algebra $\KK[Y]$ is factorially graded with respect to this action. For this purpose, we consider an affine space $\mathbb{A}^6$ with coordinates $x,y,z,u,v,w_1,w_2,w_3$ and introduce an action of the group $\mathcal{C}_4 := \langle \alpha \rangle_4$ on it as follows:

\begin{equation*}
    \alpha\cdot w_1 = i w_1,\qquad \alpha\cdot w_2 = i w_2,\qquad \alpha\cdot w_3 = i w_3,
\end{equation*}

The polynomial $f := z^4u^4 + v^4w_1^4w_2^4w_3^4$ is $\mathcal{C}_4$-homogeneous of degree $0$ and is also homogeneously irreducible. Indeed, let $f = gh$, where $g$ and $h$ are homogeneous. It is easy to see that the factorization of $f$ into irreducible factors is
\begin{equation*}
f = \prod_{i = 1}^4 (zu + \varepsilon_i vw_1w_2w_3), 
\end{equation*}
where $\varepsilon_1, \varepsilon_2, \varepsilon_3, \varepsilon_4$ are all fourth roots of $-1$. Thus $g$ and $h$ must be products of the same factors. However, every product of a nonempty proper subset of these factors is nonhomogeneous. This implies that $f$ is homogeneously irreducible.

Then, by~\cite[Lemma 2.35]{GP}, the algebra $\KK[Y]$ is  factorially graded with respect to the ($\ZZ \times \mathcal{C}_4$)-grading, where the group $\mathcal{C}_4$ acts on $\KK[Y]$ as above and $\mathbb{Z}$ degrees are $\deg(x)=-14, \deg(y)=1$, degrees of all the othervariables are zero. Then $\KK[Y]$ is  factorially graded with respect to $\mathcal{C}_4$-grading by~\cite[Theorem 1.4]{B}. So, again by~\cite[Theorem 1.4]{B} the algebra $\KK[Y]$ is  factorially graded with respect to the action of the group $\HH$.

Consider the categorical quotient $X := Y/\!/\HH$ and denote by $\pi \colon Y \rightarrow X$ the factorization morphism. Let $U \subset Y$ be the big open subset which is the complement of the subvariety $\{ u = w =0 \} \cup \{ z = v = 0 \}$. Restrict the action of $\HH$ to $U$.

We now show that every fiber of the morphism $\pi$ intersecting $U$ consists of a single $\HH$-orbit. Suppose there are two points in the same fiber intersecting $U$. The value of the function $x$ at these points is the same, since it is invariant. Without loss of generality, we may assume that the values of $u$ and $z$ at these points are nonzero. Using the action of $\TT$, we make the values of $u$ at these points equal. Then from the equality of the invariant $zu^4$ we obtain that the values of $z$ are equal. Similarly, from the invariants $vu^4$ and $yu^4$ we obtain equality of $v$ and $y$. From the invariant $zw_1^4$ we obtain equality of $w_1^4$.

Next, if the value of $w_1$ is nonzero, then, acting by an element of $\mathcal{C}_4$, we can make the values of $w_1$ equal, and from the invariants $zuw_1^3w_2$ and $zuw_1^3w_3$ we obtain equality of the functions $w_2, w_3$. If the value of $w_1$ is zero, then, since $w_2^4$ is an invariant, we can make the values of $w_2$ equal using the action of the group $\mathcal{C}_4$. Then from the invariant $w_2^3w_3$ we obtain that the values of $w_3$ are equal. If, however, the value of $w_2$ is zero, then we proceed similarly with $w_3$.
Then the values of all coordinate functions coincide, hence the points coincide. Thus the fiber indeed consists of a single $\HH$-orbit, and by Proposition~\ref{pag} the morphism $\pi$ is a Cox realization.

Now we prove that the variety $X$ is generically flexible. Consider the open set $W \subset Y$ on which all functions $y,z,u,v,w_1,w_2,w_3$ are nonzero. We now construct $\mathbb G_a$-actions commuting with the $\HH$-action.

Consider the LND of the algebra $\KK[Y]$
\begin{equation*}
\delta_{w_{1}} = 4v^4w_1^3w_2^4w_3^4\frac{\partial}{\partial x} - y^3\frac{\partial}{\partial w_1}.
\end{equation*}

It is $\TT$-homogeneous of degree $13$ and $\mathcal{C}_4$-homogeneous of degree $3$, therefore its replica $D_{w_1} := u^{13}w_2\,\delta_{w_1}$ is $\mathfrak{X}(\HH)$-homogeneous of degree $0$. Hence, the corresponding $\mathbb G_a$-action commutes with the quasitorus $\HH$ and changes only the values of the functions $x$ and $w_1$.

Similarly, with the LNDs below, one can construct  $\mathbb G_a$-actions changing respectively $z, u, v$, $w_2, w_3$ and commuting with $\HH$:
\begin{equation*}
    \delta_z = -4z^3u^4\frac{\partial}{\partial x} + y^3\frac{\partial}{\partial z}, \qquad
    D_z = w_1^8 \delta_z,
\end{equation*}
\begin{equation*}
\delta_u = 4z^4u^3\frac{\partial}{\partial x} - y^3\frac{\partial}{\partial u}, \qquad
    D_u = w_1^{13}w_2^3 \delta_u,
\end{equation*}
\begin{equation*}
    \delta_v = 4v^3w_1^4w_2^4w_3^4\frac{\partial}{\partial x} - y^3\frac{\partial}{\partial v},\qquad
    D_v = u^8\delta_v,
\end{equation*}
\begin{equation*}
    \delta_{w_2} = 4v^4w_1^4w_2^3w_3^4\frac{\partial}{\partial x} - y^3\frac{\partial}{\partial w_2},\qquad
    D_{w_2}= w_1^{12}w_3\,\delta_{w_2},
\end{equation*}
\begin{equation*}
    \delta_{w_3} = 4v^4w_1^4w_2^4w_3^3\frac{\partial}{\partial x} - y^3\frac{\partial}{\partial w_3},\qquad
    D_{w_3} = w_1^{12}w_2\,\delta_{w_3}.
\end{equation*}

Now suppose we have two points in $W$. Using the action of the torus $\TT$, we make the values of $y$ equal. Then, using the constructed $\mathbb{G}_a$-actions, we make the values of $z,u,v,w_1,w_2,w_3$ equal. After this, from the equation defining the hypersurface, the values of $x$ at these points also coincide. Consequently, the group $G$ generated by the quasitorus $\HH$ and all $\mathbb G_a$-subgroups commuting with $\HH$ acts transitively on $W$. Hence $W$ is contained in a dense $G$-orbit, which is open by local closedness of the orbits of algebraically generated groups, see~\cite[Proposition~1.3]{AFKKZ}. From this, by Proposition~\ref{pcr}, the generic flexibility of the variety $X$ follows.

We now prove that the function $y$ on $Y$ is $\mathrm{SAut}(Y)$-invariant, which implyes that $Y$ is not generically flexible, since all subsets $\{ y = c \}$ are $\mathrm{SAut}(Y)$-invariant. Since $\mathrm{SAut}(Y)$ is generated by $\mathbb{G}_a$-subgroups and the algebra of invariants of a $\mathbb{G}_a$-subgroup coincides with the kernel of the corresponding LND, it suffices to show that the function $y$ lies in the kernel of every LND on $\KK[Y]$.

Introduce the following  $\mathbb{Z}$-grading 
\begin{equation*}
    \deg(x)=3,\qquad \deg(y)=-1,
\end{equation*}
and $z,u,v,w_1,w_2,w_3$ have zero degrees. Let $\delta$ be a $\ZZ$-homogeneous LND. If $\deg\delta \geqslant 0$, then $\delta(x)$ is a homogeneous element of positive degree. Since $x$ is the only irreducible $\ZZ$-homogeneous element of positive degree, $x \mid \delta(x)$. Then by~\cite[Corollary 1.23]{Fr} we obtain $\delta(x)=0$. Consider the field $\mathbb L := \overline{\KK(x)}$. The LND $\delta$ induces an LND on the algebra
\begin{equation*}
    \mathbb L[y,z,u,v,w_1,w_2,w_3] / (\tilde{y}^3 + z^4u^4 + v^4 w_1^4 w_2^4 w_3^4),
\end{equation*}
where $\tilde{y} = x^{1/3}y$. However, by~\cite[Theorem~2]{Gaif}, there are no nonzero LNDs on this trinomial algebra. Hence $\deg\delta < 0$.

For an arbitrary LND $D$ on $\KK[Y]$, decompose it into $\ZZ$-homogeneous components:
\begin{equation*}
    D = \sum_{i=l}^k \delta_i.
\end{equation*}
Since the leading component $\delta_k$ has negative degree, all $\delta_i$ have negative degree. Then all $\delta_i(y)$ are divisible by $y$, therefore $D(y)$ is divisible by $y$, whence $D(y)=0$. Consequently, $y$ is invariant under $\mathrm{SAut}(Y)$ so $Y$ is not generically flexible.

\end{ex}

\begin{rema}\label{cep}
Since the variety $Y$ is not factorial, one can also consider the Cox construction for it. By~\cite[Proposition 2.6, Remark 2.7]{HW2}, the total coordinate space for $Y$ is the trinomial variety $Z$ with the following parameters:
\begin{equation*}
        n = 14, \,\, q = 0, \,\, r = 5, \,\, l_0 = (1,1,1,1), l_1 = (1,1), \,\, l_2 = l_3 = l_4 = l_5 = (1,3).
\end{equation*}

In terms of~\cite{IV}, $Z$ has type $V_3$. Then by~\cite[Theorem 2.6]{IV} it is flexible. Thus, using the Cox construction, we obtain the following chain of varieties: flexible $\rightarrow$ not generically flexible $\rightarrow$ generically flexible but not flexible.

\end{rema}

%%%%%%%%%%%%%%%%%%%%%%%%%%%%%%

%%%%%%%%%%%%%%%%%%%%%%%%%%%%%%

\end{document}